\documentclass[11pt,reqno]{amsart}

\usepackage[T1]{fontenc}
\usepackage{lmodern}
\usepackage[margin=1in]{geometry}
\usepackage{amsmath,amssymb,amsthm,mathtools}
\usepackage{microtype}
\usepackage{hyperref}

\hypersetup{
  colorlinks=true,linkcolor=blue,citecolor=blue,urlcolor=blue,
  pdfauthor={Muchen Ju},
  pdftitle={The maximum density of Kravitz sets tends to 1/4}
}
\numberwithin{equation}{section}
\allowdisplaybreaks[1]

\newtheorem{theorem}{Theorem}[section]
\newtheorem{lemma}[theorem]{Lemma}
\newtheorem{proposition}[theorem]{Proposition}

\newcommand{\Fp}{\mathbb{F}_p}
\newcommand{\T}{\mathbb{T}}

\title[The maximum density of Kravitz sets]%
  {The maximum density of Kravitz sets tends to \(1/4\)}
\author{Muchen Ju}
\thanks{Department of Mathematics, University of Pennsylvania.
  \href{mailto:muchenju@sas.upenn.edu}{\texttt{muchenju@sas.upenn.edu}}.}
\date{\today}

\begin{document}

\begin{abstract}
A set \(A\subseteq\Fp\) is a Kravitz set if \(A+A-2\cdot A\ne\Fp\).
We prove that every Kravitz set has size at most \((1/4+o(1))p\) as
\(p\to\infty\) through the primes. The set
\(A=\{0,\ldots,\lfloor(p+1)/4\rfloor-1\}\) gives the matching
asymptotic lower bound. The upper bound proof combines a covering
lemma on the circle with Fourier analysis and the arithmetic triangle
removal lemma.
\end{abstract}

\maketitle

\section{Introduction}

For an odd prime \(p\) and \(A\subseteq\Fp\), write
\[
  S(A)=A+A-2\cdot A=\{a+b-2c:a,b,c\in A\},
  \qquad
  M(p)=\max\{|A|:A\subseteq\Fp,\ S(A)\ne\Fp\}.
\]
A set \(A\) with \(S(A)\ne\Fp\) is called a Kravitz set. At the 2024
Edinburgh meeting on additive combinatorics, Noah Kravitz asked how
large such a set can be~\cite[Section~1]{LMPV}.

Take \(A=\{0,\ldots,\lfloor(p+1)/4\rfloor-1\}\).
For \(a,b,c\in A\), we have
\(-2(|A|-1)\le a+b-2c\le 2(|A|-1)\).
The range contains \(4|A|-3<p\) integers, so \(S(A)\ne\Fp\) and
\(M(p)\ge\lfloor(p+1)/4\rfloor\).

Kravitz conjectured the matching upper bound \(M(p)\le (1/4+o(1))p\) as
\(p\to\infty\) through the primes.
Lev, Matolcsi, Pach, and Varga~\cite{LMPV} proved \(M(p)\le 2p/7\)
for \(p>3\) via linear programming. Talia's AI-generated preprint~\cite[Section~2]{Talia}
improves the upper bound to \(5p/18\) for \(p>7\).
This paper resolves Kravitz's asymptotic \(1/4\) conjecture.

\begin{theorem}\label{thm:main}
\[
  \lim_{\substack{p\to\infty\\ p\ \mathrm{prime}}}\frac{M(p)}{p}
  =\frac14.
\]
\end{theorem}

The first step is to rule out a nonconstant three-term progression
in the complement of \(S(A)\) when \(|A|>p/4\). Rescaling makes the
three residues consecutive, so thickening \(A\) into arcs leaves the
middle point missing on the circle. The covering lemma below rules
this out by using both lifts from one summand at each doubling.

\section{A covering lemma on the circle}

Let \(\T=\mathbb{R}/\mathbb{Z}\), and let \(m\) be its Haar
probability measure, i.e. the translation-invariant measure with
\(m(\T)=1\). Write \(D(x)=2x\). All sums and translates in this
section are taken in \(\T\).

\begin{lemma}\label{lem:circle}
If \(K\subseteq\T\) is a finite union of closed arcs and
\(m(K)>1/4\), then \(K+K-DK=\T\).
\end{lemma}

\begin{proof}
Suppose \(t\notin K+K-DK\). We start with \(E=F=C=K\) and maintain
\begin{equation}\label{eq:invariant}
  E,F\subseteq C,\qquad
  (E+F)\cap(t+DC)=\varnothing,\qquad
  s:=m(E)+m(F)>\frac12,
\end{equation}
where \(E,F,C\) are finite unions of closed arcs and both \(E\) and
\(F\) have positive measure. Kemperman's
inequality~\cite[Theorem~1.1, p.~51]{Kemperman} gives
\[
  m(E+F)\ge \min\{s,1\}.
\]
For \(h\in\T\), choose \(k\in\T\) with \(Dk=h\). The identity
\(D^{-1}(X+h)=D^{-1}(X)+k\) shows that \(X\mapsto m(D^{-1}X)\) is
translation invariant. This measure has total mass one, so it equals
\(m\). In particular, \(C\subseteq D^{-1}(DC)\) gives
\(m(DC)\ge m(C)>0\). By disjointness in \eqref{eq:invariant} and
translation invariance,
\[
  m(E+F)+m(DC)\le 1.
\]
Since \(m(DC)>0\), Kemperman's inequality forces \(s<1\), and hence
\begin{equation}\label{eq:image-small}
  m(DC)\le 1-s<\frac12.
\end{equation}

For \(X\subseteq C\) a finite union of closed arcs, define
\[
  X^+=DX,\qquad
  X^-=D\bigl(X\cap(X+\tfrac12)\bigr).
\]
For \(x\in\T\), the two preimages of \(D(x)\) are \(x\) and
\(x+\tfrac12\). Thus \(D(x)\) belongs to \(X^+\) exactly when at
least one of these points lies in \(X\), and to \(X^-\) exactly when
both do. In particular,
\[
  D^{-1}(X^+)=X\cup(X+\tfrac12),\qquad
  D^{-1}(X^-)=X\cap(X+\tfrac12).
\]
Since \(D\) preserves \(m\) under inverse images, inclusion--exclusion
gives
\begin{equation}\label{eq:fibers}
  \begin{aligned}
  m(X^+)+m(X^-)
    &=m\bigl(X\cup(X+\tfrac12)\bigr)+m\bigl(X\cap(X+\tfrac12)\bigr)\\
    &=m(X)+m(X+\tfrac12)=2m(X),
  \end{aligned}
\end{equation}
where the last equality uses translation invariance.

Consider the pairs \((E^-,F^+)\) and \((E^+,F^-)\). By
\eqref{eq:fibers}, the sum of their total measures is
\[
  \bigl(m(E^-)+m(F^+)\bigr)+\bigl(m(E^+)+m(F^-)\bigr)
  =2m(E)+2m(F)=2s.
\]
Their average total is \(s\), so at least one pair has total measure
at least \(s\). Choose such a pair \((E',F')\), and put \(C'=DC\) and
\(t'=Dt\). The new sets are
finite unions of closed arcs, allowing singleton arcs. Both \(E'\)
and \(F'\) lie in \(C'\) and have positive measure, since their
total measure exceeds \(1/2\) and \(m(C')<1/2\).

We check disjointness for the new pair. If \(y\in E'+F'\), then
\(y=e'+f'\) with one of \(e',f'\) having both preimages in its
respective set \(E\) or \(F\), and the other having at least one.
Fixing a preimage of the latter and taking the two preimages of
the former shows that both preimages of \(y\) lie in \(E+F\).
On the other hand, if \(y\in t'+DC'=D(t+DC)\), then some preimage of
\(y\) lies in \(t+DC\). The disjointness in \eqref{eq:invariant}
precludes both possibilities holding for the same \(y\).
Thus \eqref{eq:invariant} holds with \(E',F',C',t'\).

Iterating, \eqref{eq:image-small} yields \(m(D^jK)<1/2\) for every
\(j\ge 1\). As \(K\) is a finite union of arcs of positive total
length, it contains an arc of some length \(\ell>0\). Its image under
\(D^j\) is the whole circle as soon as \(2^j\ell\ge 1\), which is a
contradiction.
\end{proof}

\begin{proposition}\label{prop:progression}
Let \(p\) be an odd prime. If \(A\subseteq\Fp\) and \(|A|>p/4\),
then \(\Fp\setminus S(A)\) contains no nonconstant three-term
arithmetic progression.
\end{proposition}

\begin{proof}
Suppose \(u-d,u,u+d\notin S(A)\) with \(d\ne 0\). Set \(B=d^{-1}A\)
and \(v=d^{-1}u\). The residues \(v-1,v,v+1\) are missing from \(S(B)\),
since \(S(d^{-1}A)=d^{-1}S(A)\). Identify a residue \(b\) with the grid
point \(b/p\) in \(\T\).
Choose \(0<w<1\) such that \(w|B|/p>1/4\), and let \(K\) be the union
of the closed arcs of length \(w/p\) centered at \(b/p\) for \(b\in B\).
These arcs are pairwise disjoint, so \(m(K)=w|B|/p>1/4\).

Every element of \(K+K-DK\) is at circular distance at most \(2w/p\)
from some \(z/p\) with \(z\in S(B)\). Indeed, in a representation
\(x_1+x_2-2x_3\) each \(x_i\) differs from a grid center by a real
increment of absolute value at most \(w/(2p)\).

Since \(2w/p<2/p\), a representation of \(v/p\) in \(K+K-DK\) would
give a \(z\in S(B)\) for which \(z/p\) has circular distance less
than \(2/p\) from \(v/p\). Then \(z-v\) has an integer representative in
\((-2,2)\), so \(z\in\{v-1,v,v+1\}\). All three residues lie outside
\(S(B)\). Thus \(v/p\notin K+K-DK\), contrary to Lemma~\ref{lem:circle}.
\end{proof}

\section{Almost-periods of representation counts}

For \(A\subseteq\Fp\) define
\[
  R_A(u)=p^{-2}\bigl|\{(a,b,c)\in A^3:a+b-2c=u\}\bigr|.
\]

\begin{lemma}\label{lem:almost}
For every \(\delta>0\) there is \(p_0(\delta)\) such that, for every
prime \(p\ge p_0(\delta)\) and every \(A\subseteq\Fp\), some
\(d\in\Fp\setminus\{0\}\) satisfies
\[
  \max_{u\in\Fp}|R_A(u+d)-R_A(u)|<\delta.
\]
\end{lemma}

\begin{proof}
For \(f=\mathbf{1}_A\) use the normalization
\[
  \widehat f(r)=p^{-1}\sum_{x\in\Fp} f(x)e_p(-rx),
  \qquad e_p(x)=\exp(2\pi i x/p).
\]
By character orthogonality,
\[
  \mathbf{1}_{\{a+b-2c=u\}}
  =\frac1p\sum_{r\in\Fp}e_p\bigl(r(u-a-b+2c)\bigr).
\]
Summing over \(a,b,c\in A\) and multiplying by \(p^{-2}\) yields
\[
  R_A(u)=\sum_{r\in\Fp} c_r e_p(ru),
  \qquad c_r=\widehat f(r)^2\widehat f(-2r).
\]
Choose \(\eta>0\) and an integer \(L\ge 2\) such that
\(2\eta+2\pi/L<\delta\), and take \(p\) odd with
\(p>L^{\lceil\eta^{-2}\rceil}\).
Put \(\Gamma=\{r:|\widehat f(-2r)|>\eta\}\). Since \(r\mapsto-2r\)
is a bijection, Parseval gives
\[
  \eta^2|\Gamma|
  \le \sum_{r\in\Fp}|\widehat f(-2r)|^2
  = \sum_{r\in\Fp}|\widehat f(r)|^2
  = |A|/p\le 1.
\]
The triangle inequality gives \(|\widehat f(r)|\le |A|/p\le 1\), so
\[
  \sum_{r\notin\Gamma}|c_r|\le
  \eta\sum_{r\in\Fp}|\widehat f(r)|^2\le\eta,
  \qquad
  \sum_{r\in\Fp}|c_r|\le
  \sum_{r\in\Fp}|\widehat f(r)|^2\le 1.
\]

Partition each coordinate of \(\T^\Gamma\) into \(L\) half-open
intervals of length \(1/L\). There are \(L^{|\Gamma|}<p\) boxes, so
two distinct residues \(x,y\) give vectors \((rx/p)_{r\in\Gamma}\)
and \((ry/p)_{r\in\Gamma}\) in the same box. Put \(d=x-y\).
For \(r\in\Gamma\), subtracting the two representatives from the
same interval gives a real representative \(\theta_r\) of \(rd/p\)
with \(|\theta_r|<1/L\). The bound
\(|e^{2\pi i\theta_r}-1|\le 2\pi|\theta_r|\) then gives
\(|e_p(rd)-1|\le 2\pi/L\).

For \(r\notin\Gamma\) we use \(|e_p(rd)-1|\le 2\). Subtracting the
Fourier expansions at \(u+d\) and \(u\), and using \(|e_p(ru)|=1\),
gives, for every \(u\in\Fp\),
\[
  \begin{aligned}
  |R_A(u+d)-R_A(u)|
    &\le \sum_{r\in\Fp}|c_r|\,|e_p(rd)-1|\\
    &\le \frac{2\pi}{L}\sum_{r\in\Gamma}|c_r|
          +2\sum_{r\notin\Gamma}|c_r|\\
    &\le \frac{2\pi}{L}+2\eta<\delta .
  \end{aligned}
\]
\end{proof}

\section{Proof of the density limit}

We use the arithmetic triangle removal lemma in its uniform
form~\cite[Theorem 1.5]{Green}. For every \(\rho>0\), there is
\(\delta>0\) such that if \(X,Y,Z\) are subsets of a finite abelian
group \(G\) and there are fewer than \(\delta |G|^2\) triples
\((x,y,z)\in X\times Y\times Z\) with \(x+y+z=0\), then one can
eliminate all such triples by removing at most \(\rho |G|\) elements
from each of \(X,Y,Z\).

\begin{proof}[Proof of Theorem~\ref{thm:main}]
Fix \(\varepsilon>0\), and let \(\delta\) be the removal parameter
for \(\rho=\varepsilon/12\). Take \(p\) odd and sufficiently large
for Lemma~\ref{lem:almost}. Suppose
\(|A|\ge (1/4+\varepsilon)p\) and \(t\notin S(A)\). Since \(R_A(t)=0\),
the lemma gives a nonzero \(d\) for which
\[
  R_A(t-d)<\delta,\qquad R_A(t+d)<\delta.
\]
Here the almost-period estimate is used at \(t-d\) and at \(t\),
respectively.

For each of \(u=t-d,t+d\), apply arithmetic triangle removal to
\[
  X=A,\qquad Y=A,\qquad Z=\{-2c-u:c\in A\}.
\]
The map \(c\mapsto-2c-u\) is injective, and the number of zero-sum
triples in \(X\times Y\times Z\) is \(p^2R_A(u)\). Remove from \(A\)
the points deleted in \(X\) and \(Y\), as well as the preimages of
the points deleted in \(Z\). Doing this for both \(u\), with the
removal lemma applied to the original \(A\) each time, discards at
most \(6\rho p=\varepsilon p/2\) points in all. The surviving set
\(B\) satisfies \(|B|\ge(1/4+\varepsilon/2)p>p/4\), and neither
\(t-d\) nor \(t+d\) lies in \(S(B)\). Also \(t\notin S(B)\) since
\(B\subseteq A\). Since \(p\) is odd and \(d\ne 0\), the complement of
\(S(B)\) contains the nonconstant progression \(t-d,t,t+d\), contrary
to Proposition~\ref{prop:progression}. This proves
\(\limsup_{p\to\infty}M(p)/p\le 1/4\) along the primes.
The interval construction in the introduction gives the matching lower bound.
\end{proof}

\subsection*{Acknowledgment}
The author thanks Noah Kravitz for introducing the problem at the
2025 PCMI research workshop.

\subsection*{AI disclosure}
GPT-6.2 Astra was used in developing the proof and preparing the
manuscript. The author takes full responsibility for its contents.

\bibliographystyle{amsplain}
\bibliography{references}

\end{document}